\documentclass[11pt,reqno]{amsart}
\usepackage[T1]{fontenc}
\usepackage[utf8]{inputenc}
\usepackage{lmodern,microtype,mathrsfs,amssymb,enumitem,tikz}
\usepackage[a4paper,margin=2.8cm]{geometry}
\usepackage[colorlinks,linkcolor=blue!50!black,citecolor=blue!50!black,urlcolor=blue!50!black]{hyperref}

\newtheorem{theorem}{Theorem}[section]
\newtheorem{lemma}[theorem]{Lemma}
\newtheorem{proposition}[theorem]{Proposition}
\newtheorem{corollary}[theorem]{Corollary}
\theoremstyle{definition}
\newtheorem{definition}[theorem]{Definition}
\newtheorem{example}[theorem]{Example}
\newtheorem{question}[theorem]{Question}
\theoremstyle{remark}
\newtheorem{remark}[theorem]{Remark}

\newcommand{\E}{\mathscr{E}}

\newcommand{\Sy}{\mathfrak{S}}

\newcommand{\euler}[2]{\left\langle #1 \atop #2 \right\rangle}

\DeclareMathOperator{\exc}{exc}
\DeclareMathOperator{\cyc}{cyc}
\DeclareMathOperator{\fix}{fix}

\setlist[enumerate,1]{label=\textup{(\roman*)}}

\title[Excedances of graph-supported permutations]{Excedances of graph-supported permutations\\ and the order of the vertices}

\author{Daniel Yaqubi}
\address{Department of Computer Science, University of Torbat-e Jam, Torbat-e Jam, Iran}
\email{yaqubi@tjamcaas.ac.ir}
\thanks{Corresponding author: Daniel Yaqubi (\texttt{yaqubi@tjamcaas.ac.ir}).}
\author{Madjid Mirzavaziri}
\address{Department of Pure Mathematics, Ferdowsi University of Mashhad, Mashhad, Iran}
\email{mirzavaziri@um.ac.ir}

\begin{document}
\begin{abstract}
We enumerate permutations supported on an ordered graph $G$ (each vertex fixed or sent to a neighbor) by cycles, fixed points, and excedances. The resulting polynomial is independent of the ordering if and only if every block of $G$ is complete, a property already detected by the variance of the excedance count. Writing this variance as a quadratic form on the cycle space links its minimum to the chromatic number. For edge-weighted graphs, we count the distinct polynomials via the Tutte polynomial, and we characterize the graphs whose acyclic orientations all have cospectral skew-adjacency matrices.
\end{abstract}

\maketitle

\section{Introduction}

For $\sigma\in\mathfrak S_n$, an excedance is an index
$i$ such that $i<\sigma(i)$. Two natural questions arise:
how many cycles does $\sigma$ have, and how many excedances
does it have? The first is enumerated by the Stirling
numbers of the first kind, while the second is governed
by the Eulerian numbers, encoded in the polynomial
\begin{equation}\label{Eul}
A_n(t)=\sum_{\sigma\in\mathfrak S_n}t^{\exc(\sigma)}
=\sum_{k=0}^{n-1}\euler{n}{k}t^k,
\end{equation}
where $\euler{n}{k}$ denotes the classical Eulerian
number. The joint study of these two statistics is a
classical theme in enumerative combinatorics, developed
notably by Foata and Schützenberger~\cite{FS} and
Brenti~\cite{Brenti}.

Placing the elements on the vertices of a graph and restricting permutations to move each element only along an edge leaves the first question intact. It yields the graphical Stirling numbers of the first kind introduced by Barghi~\cite{Barghi}, whose $r$-analogues and structural links we studied in~\cite{YM,YM2}. The second question is less straightforward: deciding whether an element moves upward requires comparing vertices, yet a graph carries no built-in linear order. Choosing one is unavoidable, and the graph itself offers no canonical preference.

For a complete graph, the choice is immaterial because every order recovers the classical Eulerian polynomial. For a tree, it is immaterial for a simpler reason: only fixed points and transpositions occur, and every transposition contributes a single excedance regardless of the ordering. The $4$-cycle is the smallest graph where the order genuinely enters. This naturally asks when the ordering can be ignored, which is the starting point of this paper.

The characterization is concise: the ordering is irrelevant if and only if every block of the graph is complete, that is, the graph is a block graph~\cite{Harary}. What is more surprising is how little information reveals this sensitivity. The mean number of excedances is always independent of the order, whereas the variance already detects any noncomplete block as does evaluating the polynomial at any single positive point other than $t=1$. Both facts stem from a single four-order comparison (Lemma~\ref{lem:four}) on three consecutive vertices along an induced path.

Once we know that the variance sees the order, we can ask how it does so. In Section~\ref{sec:variance}, we express it as a constant plus a quadratic form on the edge signs whose kernel is the cut space, so only the cycle component of the order matters. Its average over all orders takes a clean form, and its minimum reflects colourings: it meets the trivial lower bound precisely for bipartite graphs, while proper colourings with few colours yield orders of small variance.

This perspective also clarifies why distinct orders often produce the same polynomial. Lifting the minimum vertex above all others preserves the number of ascending arcs in every cycle; on acyclic orientations, this is the familiar reversal/lifting operation of Mosesjan and Pretzel~\cite{Pretzel}, whose equivalence classes are the toric partial orders of Develin, Macauley, and Reiner~\cite{DMR}. Using this in Section~\ref{sec:rotate}, we bound the number of distinct polynomials of a $2$-connected graph $G$ by $\lceil T_G(1,0)/2\rceil$ in terms of the Tutte polynomial $T_G$, and multiply across blocks in general. With independent edge weights, this bound is sharp: the weighted enumerator retains everything about the order except lifting and block reversals.

At $t=-1$, the polynomial captures the characteristic polynomial of a skew-adjacency matrix. Cavers et al.~\cite{Cavers} characterized graphs whose orientations all have cospectral skew-adjacency matrices as those without even cycles. More recently, Mira-Alban\'es~\cite{Mira} studied the signs induced by vertex labellings, showing that the determinant matches the matching polynomial for all labellings precisely in the absence of even cycles, while noting that mere invariance of the determinant holds more broadly for instance, for $46$ graphs on at most seven vertices containing even cycles. Theorem~\ref{thm:minus} characterizes this wider class: every block is either complete or an odd cycle. In the final section, we examine other negative values of $t$ and pose open questions.

Finally, we clarify the terminology. Eulerian-type
polynomials associated with graphs have been studied
under different conventions. For instance,
Celano, Sieger, and Spiro~\cite{CSS} define Eulerian
polynomials for digraphs by counting bijections
$\sigma:V(D)\to[n]$ according to their descents along
the arcs of $D$. Thus, in their setting, the digraph
determines which pairs are compared, whereas in the
present work the graph determines which permutations
are allowed, and the order is used to define their
excedances.

\section{Definition, specializations and basic identities}\label{sec:def}

Throughout, graphs are finite and simple. An \emph{ordered graph} is a pair $(G,<)$ consisting of a graph $G=(V,E)$ and a linear order $<$ on $V$; we write $n=|V|$.

\begin{definition}
A permutation $\sigma$ of $V$ is \emph{supported by} $G$ if, for every $v\in V$, either $\sigma(v)=v$ or $\{v,\sigma(v)\}\in E$. Write $\Sy(G)$ for the set of such permutations. For $\sigma\in\Sy(G)$, let $\cyc(\sigma)$ be the number of cycles (including fixed points), let $\fix(\sigma)$ be the number of fixed points, and set
\[
  \exc_<(\sigma)=|\{v\in V: v<\sigma(v)\}|.
\]
The \emph{Eulerian--Stirling polynomial} of $(G,<)$ is
\begin{equation}\label{eq:main-def}
  \E_{G,<}(x,y,t)=\sum_{\sigma\in\Sy(G)} x^{\cyc(\sigma)} y^{\fix(\sigma)} t^{\exc_<(\sigma)},
\end{equation}
with the convention $\E=1$ for the empty graph.
\end{definition}

We call $\E_{G,<}$ or any specialization of it \emph{order-independent} when it does not depend on the linear order $<$. At $t=1$ this is automatic, and $\E_{G,<}(x,1,1)$ recovers the generating polynomial of Barghi's graphical Stirling numbers. Recalling~\eqref{Eul}, the classical Eulerian polynomials are
\[
  A_m(t)=\sum_{\sigma\in\Sy_m} t^{\exc(\sigma)},
\]
so $A_0=A_1=1$, $A_2=1+t$, $A_3=1+4t+t^2$, and $\E_{K_n,<}(1,1,t)=A_n(t)$. On the empty graph $K_0$, we have $\E_{K_0,<}(x,y,t)=1$, while on the edgeless graph $\overline K_n$, we have $\E_{\overline K_n,<}(x,y,t)=(xy)^n$.
 A \emph{directed cycle} of $\sigma$ of length $m\ge 2$ means a cycle together with its arcs $v\to\sigma(v)$; an arc is \emph{ascending} if $v<\sigma(v)$.

\begin{lemma}\label{lem:basic-props}
Let $(G,<)$ be an ordered graph on $n$ vertices, and let $M=M_{G,<}(y,t)$ be the $V\times V$ matrix with entries
\[
M_{vv}=y,
\qquad
M_{uv}=
\begin{cases}
t, & uv\in E,\ u<v,\\
1, & uv\in E,\ u>v,\\
0, & uv\notin E,\ u\ne v.
\end{cases}
\]
Then the following properties hold:
\begin{enumerate}
\item \emph{Multiplicativity.}
For a disjoint union $G=G_1\sqcup G_2$ equipped with the induced orders,
\[
\E_{G,<}(x,y,t)
=
\E_{G_1,<_1}(x,y,t)\,\E_{G_2,<_2}(x,y,t).
\]

\item \emph{Reciprocity.}
Inversion yields the functional equation
\begin{equation}\label{eq:sym}
\E_{G,<}(x,y,t)
=
t^n\,\E_{G,<}\!\left(x,\frac{y}{t},\frac{1}{t}\right).
\end{equation}
In particular, setting $P_{G,<,f}(x,t):=[y^f]\E_{G,<}(x,y,t)$ for $0\le f\le n$, we have
\[
P_{G,<,f}(x,t)
=
t^{n-f}P_{G,<,f}\!\left(x,t^{-1}\right),
\]
so the coefficient sequence in $t$ is symmetric with respect to the index $n-f$.

\item \emph{Matrix representation.}
We have
\begin{equation}\label{eq:det}
\E_{G,<}(1,y,t)=\operatorname{per} M,
\qquad
\E_{G,<}(-1,y,t)=(-1)^n\det M.
\end{equation}
More generally,
\[
\E_{G,<}(x,y,t)=\operatorname{per}_x(M),
\]
where
\[
\operatorname{per}_x(M)
=
\sum_{\sigma\in\operatorname{Sym}(V)}
x^{\cyc(\sigma)}
\prod_{v\in V} M_{v,\sigma(v)}
\]
is the $\alpha$-permanent with parameter $\alpha=x$ in the sense of Vere-Jones~\cite{VJ}.
\end{enumerate}
\end{lemma}

\begin{proof}
For~\textup{(1)}, every permutation supported by $G_1\sqcup G_2$ leaves each component invariant, so $\Sy(G_1\sqcup G_2)\cong\Sy(G_1)\times\Sy(G_2)$. Since $\cyc$, $\fix$, and $\exc_<$ are additive across the components, the product formula follows.

For~\textup{(2)}, because $G$ is undirected, $\sigma\in\Sy(G)$ if and only if $\sigma^{-1}\in\Sy(G)$. Inversion preserves $\cyc$ and $\fix$ while interchanging ascending and descending arcs on non-fixed vertices, hence
\[
\exc_<(\sigma^{-1}) = n - \fix(\sigma) - \exc_<(\sigma).
\]
Reindexing~\eqref{eq:main-def} via $\sigma\mapsto\sigma^{-1}$ gives
\begin{align*}
\E_{G,<}(x,y,t)
&=
\sum_{\sigma\in\Sy(G)}
x^{\cyc(\sigma)}\,y^{\fix(\sigma)}\,t^{n-\fix(\sigma)-\exc_<(\sigma)} \\
&=
t^n\,\E_{G,<}\!\left(x,\frac{y}{t},\frac{1}{t}\right),
\end{align*}
which is~\eqref{eq:sym}. Extracting $[y^f]$ yields the symmetry relation for $P_{G,<,f}(x,t)$.

For~\textup{(3)}, for any $\sigma\in\operatorname{Sym}(V)$ the product $\prod_{v\in V} M_{v,\sigma(v)}$ equals $y^{\fix(\sigma)}t^{\exc_<(\sigma)}$ if $\sigma\in\Sy(G)$ and $0$ otherwise. Thus $\operatorname{per}_x(M)=\E_{G,<}(x,y,t)$ and, at $x=1$, $\E_{G,<}(1,y,t)=\operatorname{per} M$. Finally, using $\operatorname{sgn}(\sigma)=(-1)^{n-\cyc(\sigma)}$ in the Leibniz expansion gives
\[
\det M = (-1)^n \sum_{\sigma\in\Sy(G)} (-1)^{\cyc(\sigma)}\,y^{\fix(\sigma)}\,t^{\exc_<(\sigma)}
= (-1)^n\,\E_{G,<}(-1,y,t),
\]
establishing~\eqref{eq:det}.
\end{proof}

Equivalently, $\E_{G,<}(x,y,t)$ is the cycle-only part of the cover polynomial of Chung and Graham~\cite{CG} on a looped digraph with arc weights. Since $<$ enters only by orienting each edge $uv$ with $u<v$ as $u\to v$ an acyclic orientation of $G$ order-independence means invariance across acyclic orientations.

\begin{example}\label{ex:forest}
For an $n$-vertex forest $G$, every permutation in $\Sy(G)$ is a product of $k$ disjoint transpositions (forming a $k$-edge matching) and $n-2k$ fixed points, hence has $n-k$ cycles and $k$ excedances. Letting $m_k(G)$ be the number of $k$-edge matchings of $G$, we obtain
\[
\E_{G,<}(x,y,t)
=
\sum_{k\ge 0} m_k(G)\,(xy)^{n-2k}(xt)^k,
\]
so $\E_{G,<}(x,y,t)$ is a rescaled matching polynomial and is independent of $<$.
\end{example}

\begin{example}\label{ex:C4}
For $G=C_4$ with vertices listed clockwise, $\Sy(C_4)$ consists of the identity, four transpositions, two double transpositions, and the two orientations of the $4$-cycle. Thus
\[
\E_{C_4,<}(x,y,t)
=
x^4y^4+4x^3y^2t+2x^2t^2+
\begin{cases}
x(t+t^3), & \text{for ranks } 1,2,3,4,\\
2xt^2, & \text{for ranks } 1,3,2,4,
\end{cases}
\]
as the two cycle orientations have excedances $(3,1)$ for $(1,2,3,4)$ and $(2,2)$ for $(1,3,2,4)$. Hence $\E_{C_4,<}$ depends on $<$.
\end{example}

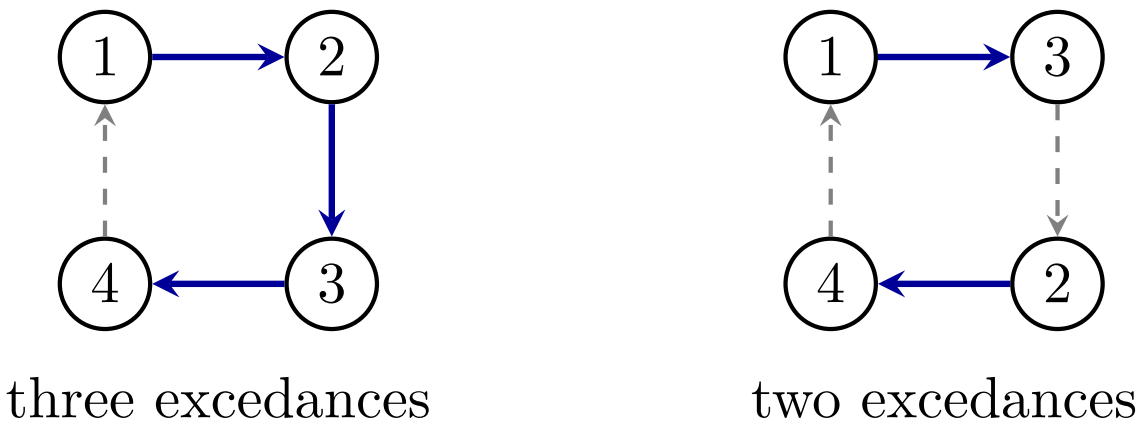
\begin{figure}[ht]
\centering
\begin{tikzpicture}[
    scale=1.5,
    >=stealth,
    v/.style={
        circle,
        draw,
        thick,
        inner sep=2pt,
        minimum size=17pt,
        fill=white
    },
    up/.style={->,very thick,blue!60!black},
    dn/.style={->,thick,dashed,gray}
]

\begin{scope}
\node[v] (a) at (0,1) {1};
\node[v] (b) at (1,1) {2};
\node[v] (c) at (1,0) {3};
\node[v] (d) at (0,0) {4};

\draw[up] (a)--(b);
\draw[up] (b)--(c);
\draw[up] (c)--(d);
\draw[dn] (d)--(a);

\node[align=center] at (.5,-.5) {three excedances};
\end{scope}

\begin{scope}[xshift=3.2cm]
\node[v] (a) at (0,1) {1};
\node[v] (b) at (1,1) {3};
\node[v] (c) at (1,0) {2};
\node[v] (d) at (0,0) {4};

\draw[up] (a)--(b);
\draw[dn] (b)--(c);
\draw[up] (c)--(d);
\draw[dn] (d)--(a);

\node[align=center] at (.5,-.5) {two excedances};
\end{scope}

\end{tikzpicture}
\caption{The clockwise rotation of $C_4$ under two
different vertex orders.}
\label{fig:C4}
\end{figure}
\section{Graphs with complete blocks}\label{sec:block}

A \emph{block} of a graph is a maximal connected subgraph with no cut vertex; consequently, every edge and every cycle lies in a unique block, and any block with at least three vertices is $2$-connected. We begin by showing that complete blocks are enough to guarantee order-independence, and then compute the polynomial in that setting.

\begin{lemma}\label{lem:cyclic}
Let $m\geq 2$. The sum of $t^{\exc(\sigma)}$
over all $(m-1)!$ cyclic permutations of
$\{1,\ldots,m\}$ is
\[
\sum_{\substack{\sigma\in\mathfrak S_m\\
                 \sigma\text{ is an }m\text{-cycle}}}
t^{\exc(\sigma)}
=tA_{m-1}(t).
\]
\end{lemma}

\begin{proof}
Every cyclic permutation of $\{1,\ldots,m\}$
can be written uniquely in the form
\[
m\longmapsto w_1\longmapsto w_2
\longmapsto\cdots\longmapsto w_{m-1}
\longmapsto m,
\]
where $w_1w_2\cdots w_{m-1}$ is a permutation of
$\{1,\ldots,m-1\}$.
Since $m$ is the largest element, the first arc
$m\to w_1$ is not ascending, whereas the last arc
$w_{m-1}\to m$ is always ascending. The remaining
arcs are ascending precisely at the ascents of the
word $w_1w_2\cdots w_{m-1}$. Thus,
\[
\exc(\sigma)
=
1+\operatorname{asc}(w_1w_2\cdots w_{m-1}),
\]
where
$
\operatorname{asc}(w_1\cdots w_{m-1})
=
|\{i: w_i<w_{i+1},\ 1\leq i\leq m-2\}|.
$
Consequently,
\[
\begin{aligned}
\sum_{\sigma}t^{\exc(\sigma)}
=
t\sum_{w\in\mathfrak S_{m-1}}
t^{\operatorname{asc}(w)}
=tA_{m-1}(t),
\end{aligned}
\]
where the last equality follows from the classical
equidistribution of ascents and excedances in
permutations.
\end{proof}

\begin{proposition}\label{prop:block}
Suppose every block of $G$ is complete, let $\Pi_{\mathrm{cl}}(G)$ be the set of partitions of $V(G)$ into cliques, and set $s_1(\pi)=|\{B\in\pi:|B|=1\}|$. Then, for every linear order $<$ on $V(G)$,
\[
\E_{G,<}(x,y,t)
=
\sum_{\pi\in\Pi_{\mathrm{cl}}(G)}
(xy)^{s_1(\pi)}
\prod_{\substack{B\in\pi\\|B|\ge 2}}
xt\,A_{|B|-1}(t).
\]
In particular, $\E_{G,<}(x,y,t)$ is independent of $<$.
\end{proposition}

\begin{proof}
For $\sigma\in\Sy(G)$, the vertex sets of its disjoint cycles form a partition of $V(G)$: transpositions correspond to edges, and any cycle of length at least three lies in a single block, hence in a clique. Conversely, every $\pi\in\Pi_{\mathrm{cl}}(G)$ arises uniquely by fixing singletons and choosing a cyclic permutation on each part $B$ with $|B|\ge 2$. Each singleton contributes $xy$, while Lemma~\ref{lem:cyclic} (applied to the induced order on $B$) gives total weight $xt\,A_{|B|-1}(t)$ for each part of size $|B|\ge 2$. Multiplying over parts and summing over $\pi\in\Pi_{\mathrm{cl}}(G)$ yields the identity.
\end{proof}
For $G=K_n$, the clique-partition formula reduces
to the exponential formula and yields the
fixed-point refinement
\[
\sum_{n\ge0}\E_{K_n,<}(x,y,t)\frac{z^n}{n!}
=
\left(
\frac{(1-t)e^{yz}}{e^{tz}-te^z}
\right)^x.
\]
Upon setting $y=1$, this reduces to the classical
Foata--Schützenberger generating function for the
joint distribution of cycles and excedances.

\begin{remark}\label{rem:forest-specialization}
Example~\ref{ex:forest} is the special case of Proposition~\ref{prop:block} for a forest $F$, whose only cliques are vertices and edges. Thus clique partitions correspond to matchings, and since $A_1(t)=1$, each $k$-edge matching contributes $(xy)^{n-2k}(xt)^k$, recovering
\[
\E_{F,<}(x,y,t)=\sum_{k\ge 0} m_k(F)\,(xy)^{n-2k}(xt)^k.
\]
\end{remark}

\section{When the order matters}\label{sec:main}

The next lemma is the centerpiece of the paper. Let $a,b,c\in V(G)$ be distinct vertices with $ab,bc\in E(G)$ and $ac\notin E(G)$. Fix a linear order on $V(G)\setminus\{a,b,c\}$ together with a contiguous slot for $\{a,b,c\}$. For each permutation $w$ of $(a,b,c)$, let $<_w$ denote the linear order on $V(G)$ obtained by placing $a,b,c$ in that slot in the order prescribed by $w$ (from lowest to highest).

Let $T=T(a,b,c)\subseteq\Sy(G)$ be the set of permutations $\sigma$ whose cycle decomposition contains either the path $a\to b\to c$ or its reverse $c\to b\to a$. For $\sigma\in T$, write $e(\sigma)$ for the number of ascending arcs of $\sigma$ outside the two arcs of this path. Since $ac\notin E(G)$, every remaining arc is incident to at least one vertex outside $\{a,b,c\}$, so $e(\sigma)$ is independent of the choice of $<_w$.

\begin{lemma}\label{lem:four}
With this notation, and writing $\E_w=\E_{G,<_w}(x,y,t)$,
\[
\E_{abc}-\E_{bac}-\E_{cab}+\E_{cba}=(t-1)^2\sum_{\sigma\in T}x^{\cyc(\sigma)}y^{\fix(\sigma)}t^{e(\sigma)} .
\]
\end{lemma}
\begin{proof}
Fix $\sigma\in\Sy(G)$. The arcs of $\sigma$ with an end outside $\{a,b,c\}$ are ascending or not independently of $w$. The remaining arcs run between $a$ and $b$ or between $b$ and $c$. Let $f_+$ be the factor contributed to $t^{\exc(\sigma)}$ by the arcs between $a$ and $b$ when $a$ is below $b$, and $f_-$ the same when $a$ is above $b$. Define $g_+$ and $g_-$ in the same way for the arcs between $b$ and $c$, with $g_+$ for $b$ below $c$. In the four orders $abc$, $bac$, $cab$, $cba$ the contributions are $f_+g_+$, $f_-g_+$, $f_+g_-$ and $f_-g_-$. The alternating sum of these is
\[
(f_+-f_-)(g_+-g_-).
\]
If $\sigma$ has none or both of the arcs $a\to b$ and $b\to a$, then $f_+=f_-$. If it has only $a\to b$, then $f_+-f_-=t-1$, and if it has only $b\to a$, then $f_+-f_-=-(t-1)$. Likewise $g_+-g_-$ is $t-1$ if $\sigma$ has only $b\to c$, it is $-(t-1)$ if $\sigma$ has only $c\to b$, and it is $0$ otherwise. Since one arc leaves $b$ and one arc enters it, the product is nonzero only if $\sigma$ contains $a\to b\to c$ or $c\to b\to a$, that is, if $\sigma\in T$. In both cases it equals $(t-1)^2$.
\end{proof}

\begin{lemma}\label{lem:path}
If some block of $G$ is not complete, then there are vertices $a,b,c$ with $ab,bc\in E$ and $ac\notin E$ such that some cycle of $G$ contains the path $a\,b\,c$.
\end{lemma}
\begin{proof}
Let $B$ be such a block. It is connected and not complete, so it has two vertices $a,c$ at distance two in $B$. Let $b$ be a common neighbour in $B$. Two adjacent vertices of $G$ in the same block are adjacent in the block, so $ac\notin E$. Since $B$ has no cut vertex, $B-b$ contains a path from $a$ to $c$. Together with $b$ it forms the required cycle.
\end{proof}
For positive real numbers $x_0,y_0$, set $Z_G(x_0,y_0)=\sum_{\sigma\in\Sy(G)} x_0^{\cyc(\sigma)}y_0^{\fix(\sigma)}$ and equip $\Sy(G)$ with the probability measure
\[
  \mathbb P_{x_0,y_0}(\sigma)=\frac{x_0^{\cyc(\sigma)}y_0^{\fix(\sigma)}}{Z_G(x_0,y_0)},
\]
which is uniform when $x_0=y_0=1$. Write $\mathbb E_{x_0,y_0}$ and $\operatorname{Var}_{x_0,y_0}$ for expectation and variance under $\mathbb P_{x_0,y_0}$. Since inversion preserves $\Sy(G)$ and the weights while satisfying $\exc_<(\sigma)+\exc_<(\sigma^{-1})=n-\fix(\sigma)$,
\begin{equation}\label{eq:mean-exc}
  \mathbb E_{x_0,y_0}[\exc_<(\sigma)]=\frac12\bigl(n-\mathbb E_{x_0,y_0}[\fix(\sigma)]\bigr),
\end{equation}
so the mean number of excedances is order-independent for every graph.

\begin{theorem}\label{thm:main}
For a finite simple graph $G$ and positive reals $x_0,y_0,t_0$ with $t_0\ne 1$, the following are equivalent:
\begin{enumerate}
  \item Every block of $G$ is complete.
  \item $\E_{G,<}(x,y,t)$ is independent of the linear order $<$.
  \item $\E_{G,<}(x_0,y_0,t_0)$ is independent of $<$.
  \item $\operatorname{Var}_{x_0,y_0}(\exc_<(\sigma))$ is independent of $<$.
\end{enumerate}
\end{theorem}

\begin{proof}
Proposition~\ref{prop:block} gives (1)$\Rightarrow$(2), and (2) immediately implies (3) and (4).

If (1) fails, Lemma~\ref{lem:path} yields vertices $a,b,c$ with $ab,bc\in E(G)$, $ac\notin E(G)$, and a cycle through $a-b-c$. Fix an order on the remaining vertices, place $a,b,c$ in three consecutive positions, and consider $<_{abc},<_{bac},<_{cab},<_{cba}$. Orienting a cycle through $a-b-c$ to contain $a\to b\to c$ and fixing all other vertices gives an element of $T=T(a,b,c)$ from Lemma~\ref{lem:four}, so
\[
  R(t)=\sum_{\sigma\in T} x_0^{\cyc(\sigma)}y_0^{\fix(\sigma)}t^{e(\sigma)} > 0 \qquad (t>0).
\]
Setting $F_w(t)=\E_{G,<_w}(x_0,y_0,t)$ and $Z=Z_G(x_0,y_0)$, Lemma~\ref{lem:four} gives
\[
  F_{abc}(t_0)-F_{bac}(t_0)-F_{cab}(t_0)+F_{cba}(t_0)=(t_0-1)^2 R(t_0)>0,
\]
refuting (3).

For (4), note that $F_w(1)=Z$ and $F_w'(1)/Z=\mathbb E_{x_0,y_0}[\exc_{<_w}(\sigma)]$, which is independent of $w$ by~\eqref{eq:mean-exc}. Differentiating Lemma~\ref{lem:four} twice at $t=1$ gives $F_{abc}''(1)-F_{bac}''(1)-F_{cab}''(1)+F_{cba}''(1)=2R(1)>0$. Since $\mathbb E_{x_0,y_0}[\exc_{<_w}(\sigma)^2]=(F_w''(1)+F_w'(1))/Z$, the same alternating combination applies to the variances:
\[
  \operatorname{Var}_{x_0,y_0}(\exc_{<_{abc}})
  -\operatorname{Var}_{x_0,y_0}(\exc_{<_{bac}})
  -\operatorname{Var}_{x_0,y_0}(\exc_{<_{cab}})
  +\operatorname{Var}_{x_0,y_0}(\exc_{<_{cba}})
  =\frac{2R(1)}{Z}>0.
\]
Hence (4) fails as well.
\end{proof}

By~\eqref{eq:det}, setting $x_0=y_0=1$ in Theorem~\ref{thm:main} shows that for any $t_0>0$ with $t_0\ne 1$, $\operatorname{per} M_{G,<}(1,t_0)$ is order-independent if and only if every block of $G$ is complete; in particular, invariance at one such $t_0$ forces invariance for all $t$.

Finally, let $<'$ be obtained from $<$ by swapping consecutive vertices $u<v$. If $uv\notin E(G)$, then $\E_{G,<'}(x,y,t)=\E_{G,<}(x,y,t)$. If $uv\in E(G)$, let $\mathcal C_{uv}(G)$ be the simple cycles containing $uv$; orient each $C\in\mathcal C_{uv}(G)$ to contain $u\to v$ and let $r_C$ count the ascending arcs among its remaining $|C|-1$ arcs (unchanged under $<'$).

\begin{proposition}\label{prop:swap}
For $uv\in E(G)$ and consecutive swap $<'$ of $u<v$,
\[
  \E_{G,<'}(x,y,t)-\E_{G,<}(x,y,t)
  = x(1-t)\sum_{C\in\mathcal C_{uv}(G)}
    \bigl(t^{r_C}-t^{|C|-1-r_C}\bigr)\,\E_{G-V(C),<}(x,y,t).
\]
\end{proposition}

\begin{proof}
A transposition $(u\,v)$ has one excedance in both orders, so only permutations containing a cycle $C\in\mathcal C_{uv}(G)$ of length $m\ge 3$ affect the difference. On $C$, the two orientations have excedances $(r_C+1,m-1-r_C)$ under $<$ and $(r_C,m-r_C)$ under $<'$, changing their combined weight by
\[
  x\bigl(t^{r_C}+t^{m-r_C}-t^{r_C+1}-t^{m-1-r_C}\bigr)
  = x(1-t)\bigl(t^{r_C}-t^{m-1-r_C}\bigr).
\]
The remaining cycles form an arbitrary element of $\Sy(G-V(C))$ with the same induced order, contributing $\E_{G-V(C),<}(x,y,t)$. Summing over $C\in\mathcal C_{uv}(G)$ completes the proof.
\end{proof}

\section{The variance and the cycle space}\label{sec:variance}

Throughout this section, fix positive real numbers $x_0,y_0$ and draw $\sigma\in\Sy(G)$ with probability proportional to $x_0^{\cyc(\sigma)}y_0^{\fix(\sigma)}$, writing $\mathbb P$, $\mathbb E$, and $\operatorname{Var}$ for this measure (suppressing the $(x_0,y_0)$ subscripts). Its first moments form the symmetric doubly stochastic matrix $P_{uv}=\mathbb P(\sigma(u)=v)$, and by~\eqref{eq:mean-exc} the mean of $\exc_<(\sigma)$ is $(n-\operatorname{tr}P)/2$. Because this mean is order-independent, detecting the order requires second moments—which live on the edges.

Fix a reference orientation on every edge $e\in E(G)$. For a directed cycle $C$ of length at least three, define $\chi_C\in\mathbb R^{E(G)}$ by $\chi_C(e)=1$ if $C$ traverses $e$ in the reference direction, $\chi_C(e)=-1$ if against it, and $\chi_C(e)=0$ if $e\notin E(C)$. These vectors span the \emph{cycle space} of $G$, of dimension $|E|-n+c$ where $c$ is the number of connected components. Its orthogonal complement is the \emph{cut space}, consisting of all coboundaries $\delta f$ given by $(\delta f)(e)=f(v)-f(u)$ for $f\colon V\to\mathbb R$ and reference edge $u\to v$.

For $\sigma\in\Sy(G)$, set
\[
  \chi_\sigma = \sum_{C} \chi_C,
\]
where the sum runs over all cycles of $\sigma$ of length at least three, and define the $E\times E$ covariance-type matrix
\[
  K_G = \mathbb E\bigl(\chi_\sigma \chi_\sigma^{\mathsf T}\bigr).
\]
Finally, for a linear order $<$, let $\varepsilon_<\in\{\pm 1\}^{E(G)}$ have entry $\varepsilon_<(e)=1$ if the reference orientation of $e$ is ascending under $<$, and $\varepsilon_<(e)=-1$ otherwise. On any directed cycle $C$, the pairing $\langle \chi_C,\varepsilon_<\rangle$ equals the number of ascending arcs of $C$ minus the number of non-ascending arcs; we call it the \emph{circulation} of $<$ around $C$.

\begin{theorem}\label{thm:variance}
For every graph $G$ the following hold.
\begin{enumerate}
\item We have
\[
K_G=\sum_C\mathbb P(C\text{ is a cycle of }\sigma)\,\chi_C\chi_C^{\mathsf T},
\]
where $C$ runs over all directed cycles of length at least three. The matrix $K_G$ is positive semidefinite, its kernel is the cut space of $G$ and its image is the cycle space.
\item For every order $<$,
\[
\operatorname{Var}\bigl(\exc_<(\sigma)\bigr)=\tfrac14\operatorname{Var}\bigl(\fix(\sigma)\bigr)+\tfrac14\,\varepsilon_<^{\mathsf T}K_G\,\varepsilon_< .
\]
\item The mean of $\varepsilon_<^{\mathsf T}K_G\,\varepsilon_<$ over all $n!$ orders is $\frac13\operatorname{tr}K_G=\frac13\,\mathbb E(\ell(\sigma))$, where $\ell(\sigma)$ is the number of vertices on cycles of $\sigma$ of length at least three.
\end{enumerate}
\end{theorem}
\begin{proof}
(i) Expand $\chi_\sigma\chi_\sigma^{\mathsf T}$ as a sum over pairs $C,C'$ of cycles of $\sigma$. If $C\ne C'$, reversing $C$ and keeping the other cycles changes the sign of $\chi_C\chi_{C'}^{\mathsf T}$ and preserves the probability of $\sigma$. So these terms cancel, and the terms with $C=C'$ give the formula. Every coefficient is positive, since the permutation that rotates $C$ and fixes all other vertices is in $\Sy(G)$. So $K_G$ is positive semidefinite, and $z^{\mathsf T}K_Gz=0$ if and only if $\langle\chi_C,z\rangle=0$ for all $C$, that is, if $z$ is in the cut space. The image of a symmetric matrix is the orthogonal complement of its kernel.

(ii) A transposition has one ascending arc and one other arc. Hence $\langle\chi_\sigma,\varepsilon_<\rangle$ is the number of ascending arcs of $\sigma$ minus the number of its other arcs, and
\begin{equation}\label{eq:exc}
\exc_<(\sigma)=\tfrac12\bigl(n-\fix(\sigma)+\langle\chi_\sigma,\varepsilon_<\rangle\bigr).
\end{equation}
Replacing $\sigma$ by $\sigma^{-1}$ changes the sign of $\langle\chi_\sigma,\varepsilon_<\rangle$ and preserves $\fix(\sigma)$ and the probability. So $\langle\chi_\sigma,\varepsilon_<\rangle$ has mean $0$ and is uncorrelated with $\fix(\sigma)$, and its variance is $\varepsilon_<^{\mathsf T}K_G\,\varepsilon_<$.

(iii) By (i) it is enough to show that the mean of $\langle\chi_C,\varepsilon_<\rangle^2$ over all orders is $m/3$ for a directed cycle $C$ of length $m\ge3$. Write $\langle\chi_C,\varepsilon_<\rangle=\eta_1+\dots+\eta_m$ with $\eta_i=\pm1$ according to whether the $i$-th arc is ascending. If two arcs are disjoint, the corresponding signs are independent with mean $0$. Two consecutive arcs $u\to v\to w$ have equal signs when $v$ is between $u$ and $w$, which happens with probability $1/3$. So the mean of the product of their signs is $\frac13-\frac23=-\frac13$. There are $m$ pairs of consecutive arcs, and the mean of the square is $m-\frac{2m}{3}=\frac m3$. Finally, $\operatorname{tr}(\chi_C\chi_C^{\mathsf T})=|C|$.
\end{proof}

By Theorem~\ref{thm:main}, the variance is the same for all orders exactly when the blocks of $G$ are complete. In this case every order gives the mean value
\[
\tfrac14\operatorname{Var}(\fix(\sigma))+\tfrac1{12}\,\mathbb E(\ell(\sigma)).
\]
For example, let $G=K_n$ with $n\ge3$ and $x_0=y_0=1$. A uniformly random permutation has on average one fixed point and half a transposition, and $\fix$ has variance $1$. This gives $\frac14+\frac{n-2}{12}=\frac{n+1}{12}$, the well-known variance of the Eulerian distribution.

For other graphs we can ask how small the variance can be. The least conceivable value is $\frac14\operatorname{Var}(\fix(\sigma))$. The next result compares the distance from it with the chromatic number.
\begin{corollary}
For every graph $G$, the average of the excedance
variance over all linear orders of $V(G)$ is
\[
\frac1{n!}\sum_{<}
\operatorname{Var}(\exc_<(\sigma))
=
\frac14\operatorname{Var}(\fix(\sigma))
+\frac1{12}\mathbb E[\ell(\sigma)].
\]
In particular, if every block of $G$ is complete,
then this value is the common variance for every
vertex order.
\end{corollary}
\begin{theorem}\label{thm:chi}
Let $G$ be a graph with chromatic number $k\ge2$, and let $q(G)$ be the minimum of $\varepsilon_<^{\mathsf T}K_G\,\varepsilon_<$ over all orders. Then
\[
\mathbb E\bigl(o(\sigma)\bigr)\ \le\ q(G)\ \le\ \Bigl(1-\frac2k\Bigr)^{2}\,\mathbb E\Bigl(\sum_{C}|C|^2\Bigr),
\]
where $o(\sigma)$ is the number of cycles of $\sigma$ of odd length at least three, and $C$ runs over the cycles of $\sigma$ of length at least three. In particular, some order satisfies $\operatorname{Var}(\exc_<(\sigma))=\frac14\operatorname{Var}(\fix(\sigma))$ if and only if $G$ is bipartite.
\end{theorem}
\begin{proof}
By Theorem~\ref{thm:variance}(i),
\[
\varepsilon_<^{\mathsf T}K_G\,\varepsilon_<=\mathbb E\Bigl(\sum_C\langle\chi_C,\varepsilon_<\rangle^2\Bigr).
\]
If $|C|$ is odd, then the circulation around $C$ is an odd integer, and its square is at least $1$. This gives the lower bound. For the upper bound take a proper colouring of $G$ with the colours $1,\dots,k$, and an order in which vertices of smaller colour come first. Let a directed cycle $C$ have $a$ ascending and $d$ other arcs. Along an ascending arc the colour grows by at least $1$ and at most $k-1$, along the others it drops by at least $1$ and at most $k-1$, and the total change is $0$. So $a\le(k-1)d$ and $d\le(k-1)a$. Hence $a,d\ge|C|/k$, and $|a-d|\le(1-\frac2k)|C|$. If $G$ is bipartite, the upper bound is $0$. If it is not, it contains an odd cycle, and the lower bound is positive.
\end{proof}

The order used in this proof is the one from Minty's theorem~\cite{Minty}, which says that $G$ is $k$-colourable if and only if it has an orientation with at least $|C|/k$ arcs in each direction around every cycle $C$. Goddyn, Tarsi and Zhang~\cite{GTZ} obtained the circular chromatic number in the same way. These results measure the imbalance of the worst cycle, while the variance measures it on average.

\begin{example}\label{ex:bip}
Let $G$ be bipartite with parts $A$ and $B$, and suppose
that every vertex of $A$ precedes every vertex of $B$.
Every nontrivial cycle of $\sigma\in\Sy(G)$ alternates
between $A$ and $B$, so it has equally many ascending and
descending arcs. Hence
\[
\exc_<(\sigma)=\frac{1}{2}\bigl(n-\fix(\sigma)\bigr),
\]
and the minimum in Theorem~\ref{thm:chi} is attained.

For $G=K_{p,q}$, choose the $i$ moved vertices in each part.
The arcs from $A$ to $B$ give a bijection in $i!$ ways, while
the permutation $\tau=\sigma^2|_A$ on the selected vertices
of $A$ is arbitrary and has the same number of cycles as
$\sigma$. Thus
\begin{align*}
\E_{K_{p,q},<}(x,y,t)
&=\sum_{i=0}^{\min(p,q)}
\binom{p}{i}\binom{q}{i}\,i!\,(xy)^{p+q-2i}t^i
\sum_{\tau\in\mathfrak S_i}x^{\cyc(\tau)}\\
&=\sum_{i=0}^{\min(p,q)}
\binom{p}{i}\binom{q}{i}\,i!\,(xy)^{p+q-2i}t^i
\sum_{c=0}^{i}{i\brack c}x^c\\
&=\sum_{i=0}^{\min(p,q)}
\binom{p}{i}\binom{q}{i}\,i!\,(xy)^{p+q-2i}t^i
x(x+1)\cdots(x+i-1).
\end{align*}
Here ${i\brack c}$ denotes the unsigned Stirling number
of the first kind, and the empty product is $1$.
Setting $y=t=1$ recovers Barghi's formula
\cite[Theorem~2.3]{Barghi}.
\end{example}

\begin{example}\label{ex:Cn}
Let $G=C_n$ with $n\ge3$ and $x_0=y_0=1$. The number of matchings of $C_n$ is the Lucas number $L_n$, so $|\Sy(C_n)|=L_n+2$. If the clockwise rotation has $k$ ascending arcs, then
\[
\operatorname{Var}(\exc_<(\sigma))=\tfrac14\operatorname{Var}(\fix(\sigma))+\frac{(n-2k)^2}{2(L_n+2)} .
\]
The variance is smallest when the ascending arcs are as close as possible to one half of all arcs, and it is largest for $k=1$, when the vertices are ordered along the cycle.
\end{example}

\section{Rotating the order}\label{sec:rotate}

By \eqref{eq:exc}, the polynomial $\E_{G,<}$ is determined by the circulations of $<$ around the cycles of $G$. We now describe when two orders have the same circulations. Call two orders on $V$ \emph{equivalent} if one can be obtained from the other by a sequence of the following moves and their inverses.
\begin{itemize}
\item The smallest vertex becomes the largest, and the order of the others does not change.
\item Two vertices which are consecutive in the order and not adjacent in $G$ are interchanged.
\end{itemize}
The second move does not change the orientation of any edge. The first one reverses all edges at a vertex which is a source of the acyclic orientation given by $<$, and turns it into a sink. In the language of orientations, the following result is due to Pretzel~\cite{Pretzel}. We include a short proof.

\begin{proposition}\label{prop:pretzel}
Two orders $<$ and $<'$ are equivalent if and only if they have the same circulation around every directed cycle of $G$ of length at least three. In particular, equivalent orders satisfy $\E_{G,<}=\E_{G,<'}$.
\end{proposition}
\begin{proof}
Let $C$ be a directed cycle through the vertex $v$ which is moved from the bottom to the top. Before and after the move, exactly one of the two arcs of $C$ at $v$ is ascending. So the circulation around $C$ is the same. The second move changes nothing.

Conversely, suppose that all circulations agree. Then $\varepsilon_{<'}-\varepsilon_<$ is in the cut space, and its entries are $0$ or $\pm2$. So there is an integer-valued function $f$ on $V$ with $\varepsilon_{<'}-\varepsilon_<=2\,\delta f$, and we may choose $f$ to have minimum $0$ on each component of $G$. If $f=0$, then $<$ and $<'$ give the same acyclic orientation. Any two linear extensions of a finite partial order are connected by interchanges of consecutive incomparable elements, and incomparable vertices are not adjacent, so $<$ and $<'$ are equivalent. Suppose that $f\neq0$ and let $M>0$ be its maximum. If $u<v$ and $uv\in E$, then $f(v)-f(u)\in\{0,-1\}$. Hence the smallest vertex $v$ with $f(v)=M$ has no smaller neighbour. By moves of the second kind we can bring $v$ to the bottom of the order, and then we move it to the top. This changes $\varepsilon_<$ exactly at the edges at $v$, and the new difference is $2\,\delta f'$, where $f'(v)=f(v)-1$ and $f'=f$ elsewhere. We have $f'\ge0$, and the sum of the values has dropped by one. After finitely many steps the function is $0$.

The last statement follows from \eqref{eq:exc}, applied to each $\sigma\in\Sy(G)$.
\end{proof}

The number of equivalence classes is $T_G(1,0)$, where $T_G(x,y)$ is the Tutte polynomial; see Macauley and Mortveit~\cite{MM} and Develin, Macauley and Reiner~\cite{DMR}. For comparison, the number of all acyclic orientations is $T_G(2,0)$. If an order is reversed, all circulations change their signs. Macauley and Mortveit~\cite{MM2} showed that for a connected graph this involution has one fixed class if $G$ is bipartite and none otherwise. So up to reversal there are $\lceil T_G(1,0)/2\rceil$ classes.

For our purpose we can reverse each block separately. A cycle lies in one block, so an equivalence class is given by its circulations in the single blocks, and these can be chosen independently, because an orientation of $G$ is acyclic if and only if its restriction to every block is acyclic. Call two orders \emph{similar} if, for every block $B$ of $G$,
there exists $\varepsilon_B\in\{1,-1\}$ such that
\[
\operatorname{circ}_{<'}(C)
=\varepsilon_B\operatorname{circ}_{<}(C)
\]
for every cycle $C$ contained in $B$. By the result just quoted, the number of similarity classes is
\[
N(G)=\prod_{B}\Bigl\lceil\frac{T_B(1,0)}2\Bigr\rceil,
\]
where $B$ runs over the blocks of $G$. We will show that $N(G)$ is an upper bound for the number of different polynomials, and that it is the exact number if every edge has its own weight. For independent variables $z_e$, $e\in E$, let
\[
\E_{G,<}(x,y,t;z)=\sum_{\sigma\in\Sy(G)}x^{\cyc(\sigma)}y^{\fix(\sigma)}t^{\exc_<(\sigma)}\prod_{v:\,\sigma(v)\ne v}z_{\{v,\sigma(v)\}} .
\]

\begin{lemma}\label{lem:product}
Let $B$ be a $2$-connected graph, and let $\alpha,\beta$ be linear functions on its cycle space such that $\alpha(\chi_C)\beta(\chi_C)=0$ for every cycle $C$. Then $\alpha=0$ or $\beta=0$.
\end{lemma}
\begin{proof}
We use induction on the number of edges. If $B$ is a cycle, its cycle space has dimension one and the claim is clear. Otherwise, by an open ear decomposition of $B$, we may write
$B=H\cup P$, where $H$ is a proper $2$-connected subgraph
and $P$ is an open ear with distinct ends $p,q\in V(H)$. By induction, one of the two functions, say $\alpha$, vanishes on the cycle space of $H$. Suppose that $\alpha\ne0$. A cycle that contains $P$ consists of $P$ and a path from $q$ to $p$ in $H$. If we direct all these cycles along $P$ in the same way, then the difference of any two of them is in the cycle space of $H$, so $\alpha$ takes the same value on all of them. This value is not $0$, since the cycle space of $B$ is spanned by that of $H$ and one such cycle. Hence $\beta$ vanishes on all cycles that contain $P$. Now let $C$ be a cycle of $H$.By the $2$-connectivity of $H$ and Menger's theorem,
there are two vertex-disjoint paths from $p$ and $q$
to distinct vertices of $C$, respectively, where
either path is allowed to have length zero. Together with the two arcs of $C$ between their ends they form two paths from $q$ to $p$, whose difference is $\pm\chi_C$. So $\chi_C$ is, up to sign, the difference of two cycles containing $P$, and $\beta(\chi_C)=0$. Thus $\beta=0$.
\end{proof}
The lemma ~\ref{lem:product}, also shows that independent edge weights distinguish
all similarity classes. Indeed, if two weighted polynomials
are equal, then, for every cycle $C$ of length $\ell$, the
coefficient of $z_C=\prod_{e\in E(C)}z_e$ is
\[
x^{n-\ell+1}y^{n-\ell}
\bigl(t^{a_<(C)}+t^{\ell-a_<(C)}\bigr),
\]
where $a_<(C)$ is the number of ascending arcs in a fixed
direction around $C$. Thus the circulations of the two orders
agree up to sign on every cycle. Applying
Lemma~\ref{lem:product} to each block shows that the signs
are constant within each block. Hence the two orders are
similar. Consequently, the number of distinct weighted
polynomials is exactly $N(G)$, while $N(G)$ is an upper bound
for the number of distinct unweighted polynomials.
\begin{corollary}\label{cor:cactus}
Let $G$ be a cactus graph whose cycle blocks have lengths
$m_1,\ldots,m_s$. Then
\[
N(G)=
\prod_{j=1}^{s}
\left\lceil\frac{m_j-1}{2}\right\rceil.
\]
\end{corollary}
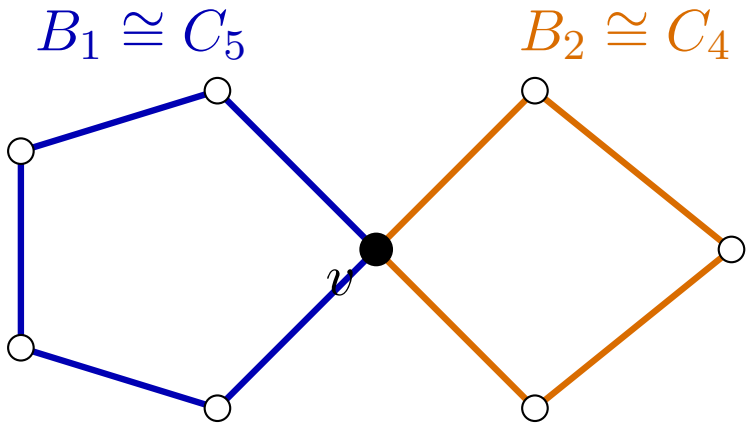
\begin{figure}[ht]
\centering
\begin{tikzpicture}[
  vertex/.style={circle,draw=black,fill=white,
                 inner sep=1.7pt},
  cutvertex/.style={circle,draw=black,fill=black,
                    inner sep=2.1pt}
]
\coordinate (v) at (0,0);
\coordinate (a) at (-1.05,1.05);
\coordinate (b) at (-2.35,0.65);
\coordinate (c) at (-2.35,-0.65);
\coordinate (d) at (-1.05,-1.05);
\coordinate (e) at (1.05,1.05);
\coordinate (f) at (2.35,0);
\coordinate (g) at (1.05,-1.05);

\draw[blue!70!black,line width=1.2pt]
(v)--(a)--(b)--(c)--(d)--cycle;

\draw[orange!85!black,line width=1.2pt]
(v)--(e)--(f)--(g)--cycle;

\foreach \p in {a,b,c,d,e,f,g}
  \node[vertex] at (\p) {};

\node[cutvertex] at (v) {};
\node[below left] at (v) {$v$};

\node[blue!70!black] at (-1.55,1.42)
  {$B_1\cong C_5$};
\node[orange!85!black] at (1.65,1.42)
  {$B_2\cong C_4$};
\end{tikzpicture}
\caption{A cactus graph with two cycle blocks sharing
an articulation vertex.}
\label{fig:two-cycle-blocks}
\end{figure}
\begin{remark}\label{rem:complete-graph}
For the complete graph $K_n$, we have
\[
T_{K_n}(1,0)=(n-1)!,
\]
and hence
\[
N(K_n)=
\left\lceil\frac{(n-1)!}{2}\right\rceil.
\]
Nevertheless, $\E_{K_n,<}(x,y,t)$ is independent
of the order $<$. Indeed, any two orders are related
by an order-preserving relabelling, and conjugation
by this relabelling preserves the number of cycles,
fixed points and excedances. Thus $K_n$ has only one
unweighted polynomial, although its number of distinct
weighted polynomials is
$\lceil (n-1)!/2\rceil$.
\end{remark}
\begin{theorem}\label{thm:tutte}
Let $G$ be a graph.
\begin{enumerate}
\item There are at most $N(G)$ different polynomials $\E_{G,<}(x,y,t)$.
\item There are exactly $N(G)$ different polynomials $\E_{G,<}(x,y,t;z)$. More precisely, two orders have the same weighted polynomial if and only if they are similar.
\item If no two cycles of $G$ have the same length, then there are exactly $N(G)$ different polynomials $\E_{G,<}(x,y,t)$.
\end{enumerate}
\end{theorem}
\begin{proof}
Let $<$ and $<'$ be similar, and let $U$ be the set of blocks on which their circulations are opposite. For $\sigma\in\Sy(G)$ let $\sigma'$ be obtained from $\sigma$ by reversing all cycles of length at least three that lie in blocks of $U$. The map $\sigma\mapsto\sigma'$ is an involution of $\Sy(G)$ which preserves $\cyc$, $\fix$ and the product of the weights, and by \eqref{eq:exc} we have $\exc_{<'}(\sigma')=\exc_<(\sigma)$. So similar orders have the same weighted polynomial, and for $z_e=1$ we obtain (i).

Conversely, suppose that $<$ and $<'$ have the same weighted polynomial. Let $C$ be a cycle of $G$ of length $m$. The only elements of $\Sy(G)$ with $n-m$ fixed points and with the weight $\prod_{e\in C}z_e$ are the two rotations of $C$. They contribute $x^{n-m+1}y^{n-m}(t^k+t^{m-k})\prod_{e\in C}z_e$, where $k$ is the number of ascending arcs in one of the directions, and the circulation around $C$ is $\pm(2k-m)$. So the polynomial determines the absolute value of the circulation around every cycle. Let $h$ and $h'$ be the linear functions on the cycle space of a block $B$ given by $h(\chi_C)=\langle\chi_C,\varepsilon_<\rangle$ and $h'(\chi_C)=\langle\chi_C,\varepsilon_{<'}\rangle$. Then $(h-h')(h+h')$ vanishes at each $\chi_C$, and Lemma~\ref{lem:product} gives $h'=h$ or $h'=-h$. This holds for each block, so $<$ and $<'$ are similar. This proves (ii).

For (iii), note that the elements of $\Sy(G)$ with $n-m$ fixed points and $n-m+1$ cycles are the rotations of the cycles of length $m$. If there is at most one such cycle for each $m$, then the unweighted polynomial also determines the absolute values of all circulations, and we conclude as before.
\end{proof}

\begin{proposition}\label{prop:Cn}
For $n\ge3$ the number of different polynomials $\E_{C_n,<}(x,y,t)$ of the cycle $C_n$ is $\lfloor n/2\rfloor$.
\end{proposition}
\begin{proof}
We have $T_{C_n}(x,y)=x^{n-1}+\dots+x^2+x+y$, so $T_{C_n}(1,0)=n-1$ and $N(C_n)=\lceil (n-1)/2\rceil=\lfloor n/2\rfloor$. Now apply Theorem~\ref{thm:tutte}(iii). The polynomials correspond to the values of $\min(k,n-k)$, where $k$ is the number of ascending arcs of a rotation.
\end{proof}

Complete graphs are at the other extreme: $T_{K_n}(1,0)=(n-1)!$, while there is only one polynomial without weights. The automorphisms of $G$ explain a part of such coincidences, since they permute the similarity classes and preserve $\E_{G,<}(x,y,t)$.

\begin{remark}
The polynomial $\E_{G,<}$ does not determine the distance in $G$ between the smallest and the largest vertex. In fact, if $G$ has an edge, every order is equivalent to one in which these two vertices are adjacent. To see this, write the vertices around a circle in their order, and among all pairs of adjacent vertices $u,w$ choose one with the smallest distance on the circle. If this distance is greater than one, then $u$ is not adjacent to the vertex next to it on the way to $w$, and we can interchange the two, after a rotation if necessary. So we may assume that $u$ and $w$ are next to each other on the circle, and a rotation brings one of them to the bottom and the other to the top.
\end{remark}

\section{The point \texorpdfstring{$t=-1$}{t=-1}}\label{sec:minus}

At $t=-1$ the sum in Lemma~\ref{lem:four} has terms of both signs, and cancellation really occurs. If $C$ is a directed cycle of odd length $m\ge3$, then $C$ and its reverse have $k$ and $m-k$ ascending arcs for some $k$, so their contributions cancel for every order. For instance, nothing at $t=-1$ can detect the order of the vertices of a $5$-cycle. We show that this is the only new phenomenon. The proof needs averages over all orders.

\begin{lemma}\label{lem:average}
Let $C$ be a directed cycle of length $m\ge2$. Over a uniformly random order of its vertices, the mean of $t^{k}$, where $k$ is the number of ascending arcs of $C$, is $t\,A_{m-1}(t)/(m-1)!$. If $m$ is even, this mean is not zero at $t=-1$.
\end{lemma}
\begin{proof}
Relabelling the vertices by their ranks turns a uniformly random order into a uniformly random cyclic permutation of $\{1,\dots,m\}$, so the first claim is Lemma~\ref{lem:cyclic}. For the second, it is well known that $A_{2r+1}(-1)=(-1)^rT_{2r+1}$, where $T_1,T_3,T_5,\dots=1,2,16,\dots$ are the tangent numbers~\cite{FS}.
\end{proof}

The use of Eulerian polynomials and tangent numbers to average signs over labellings appears also in~\cite{Mira}. We also need a purely graph-theoretic fact.

\begin{lemma}\label{lem:even}
Let $B$ be a $2$-connected graph such that the endpoints of every two-edge subpath of an even cycle of $B$ are adjacent. Then $B$ is complete or an odd cycle.
\end{lemma}
\begin{proof}
Suppose first that $B$ has no even cycle. If $B$ were not itself a cycle, it would contain a cycle together with a path joining two of its vertices and otherwise disjoint from it. Among the three paths that then join these two vertices, two have lengths of the same parity, and they form an even cycle, a contradiction. So $B$ is an odd cycle.

Now let $B$ have an even cycle. We claim that the vertices of every even cycle $v_1v_2\cdots v_k$ form a clique, and we use induction on $k$. For $k=4$ the hypothesis gives both diagonals. Let $k\ge6$, with indices modulo $k$. For each $i$, the edges $v_{i-1}v_{i+1}$ and $v_{i+1}v_{i+3}$ allow us to skip $v_i$ and $v_{i+2}$, which leaves an even cycle of length $k-2$ on the other vertices. These form a clique by induction. Given two vertices of the cycle, at most four values of $i$ skip one of them. Since $k>4$, some $i$ skips neither, and so the two vertices are adjacent.

Let $K$ be a largest clique of $B$. By the claim, $|K|\ge4$. Suppose that $K\ne V(B)$. As $B$ is $2$-connected, there is a path $P$ of length $\ell\ge2$ whose ends $p,q$ are distinct vertices of $K$ and whose inner vertices lie outside $K$. We close $P$ to a cycle inside $K$, using either all vertices of $K$ or all of them except one vertex $r\ne p,q$. One of these two cycles is even, and by the claim its vertex set is a clique $K'$. If all vertices of $K$ were used, $K'$ is larger than $K$, a contradiction. Otherwise $|K'|=|K|-1+(\ell-1)$, so $\ell=2$ by the choice of $K$, and the only inner vertex $u$ of $P$ is adjacent to every vertex of $K\setminus\{r\}$. Choose distinct $s,s'\in K\setminus\{r\}$. The $4$-cycle $r\,s\,u\,s'$ shows that $r$ and $u$ are adjacent. Then $K\cup\{u\}$ is a clique, again a contradiction. So $B$ is complete.
\end{proof}

\begin{theorem}\label{thm:minus}
Let $G$ be a graph and let $x_0\neq0$ be a real number. The following are equivalent.
\begin{enumerate}
\item Every block of $G$ is complete or an odd cycle.
\item The polynomial $\E_{G,<}(x,y,-1)$ is order-independent.
\item The polynomial $\E_{G,<}(x,1,-1)$ is order-independent.
\item The polynomial $\E_{G,<}(x_0,y,-1)$ is order-independent.
\end{enumerate}
\end{theorem}
\begin{proof}
Assume (i). Consider the permutations in $\Sy(G)$ that have a cycle of odd length at least three. Fix a numbering of $V$ that has nothing to do with $<$, and in each such permutation reverse the odd cycle, of length at least three, that contains the smallest possible number. This is an involution which preserves $\cyc$ and $\fix$ and changes the parity of $\exc_<$, so these permutations contribute $0$ in total. In the remaining permutations every nontrivial cycle has even length. Such a cycle is a transposition or lies in a complete block, so its vertices form a clique. As in Proposition~\ref{prop:block}, the sum of what remains runs over the partitions of $V$ into cliques of size one or of even size, and each part $B$ with $|B|\ge2$ contributes $-x\,A_{|B|-1}(-1)$. This does not depend on the order, which proves (ii). Clearly (ii) implies (iii) and (iv).

Now assume that (i) fails. By Lemma~\ref{lem:even}, applied to a block which is neither complete nor an odd cycle, there are $a,b,c$ with $ab,bc\in E$ and $ac\notin E$ such that the path $a\,b\,c$ lies on an even cycle. Let $k$ be the smallest length of an even cycle of $G$ containing this path. If (iii) or (iv) holds, then the corresponding specialization of
\begin{equation}\label{eq:S}
\sum_{\sigma\in T}x^{\cyc(\sigma)}y^{\fix(\sigma)}(-1)^{e(\sigma)}
\end{equation}
vanishes for every choice in Lemma~\ref{lem:four} of an order on $V\setminus\{a,b,c\}$ and of a place for $a,b,c$. Such a choice is an order on $(V\setminus\{a,b,c\})\cup\{z\}$, where the new element $z$ marks the place. We average \eqref{eq:S} over all these orders.

Let $\sigma\in T$, let $C$ be the directed cycle of $\sigma$ through $a,b,c$, and let $m$ be its length. As $ac\notin E$, we have $m\ge4$. If $m$ is odd, reversing $C$ gives another element of $T$ with the same number of cycles and fixed points. The $m-2$ arcs of $C$ counted by $e$ change their type, and $m-2$ is odd, so the two terms cancel. If $m$ is even, the $m-2$ arcs of $C$ counted by $e$ form a directed cycle on $z$ and the $m-3$ vertices of $C$ other than $a,b,c$. The relative order of these $m-2$ elements is uniformly random and independent of the relative order of the vertices outside $C$. By Lemma~\ref{lem:average} the mean of $(-1)^{e(\sigma)}$ is therefore the product of
\[
\mu_m=-\frac{A_{m-3}(-1)}{(m-3)!}\neq0
\]
and of a factor that comes from the other cycles of $\sigma$, equal to $1$ if $\sigma$ fixes the vertices outside $C$.

It remains to look at the extreme terms with $m$ even. We have $m\ge k$, hence $\fix(\sigma)\le n-m\le n-k$ and $\cyc(\sigma)\le 1+n-m\le n-k+1$. In both cases equality holds only if $m=k$ and $\sigma$ fixes all vertices outside $C$. Let $N>0$ be the number of directed cycles of length $k$ containing $a\to b\to c$ or $c\to b\to a$. Then in the average of \eqref{eq:S} the coefficient of $x^{n-k+1}$ for $y=1$ is $N\mu_k\ne0$, and the coefficient of $y^{n-k}$ for $x=x_0$ is $N\mu_kx_0^{\,n-k+1}\neq0$. So neither (iii) nor (iv) can hold.
\end{proof}

For $x_0=-1$ we get a statement about matrices. Given an orientation of $G$, its \emph{skew-adjacency matrix} $S$ has $S_{uv}=1$ and $S_{vu}=-1$ for each arc $u\to v$, and zeros elsewhere.

\begin{corollary}\label{cor:skew}
The skew-adjacency matrices of the acyclic orientations of $G$ all have the same characteristic polynomial if and only if every block of $G$ is complete or an odd cycle.
\end{corollary}
\begin{proof}
The acyclic orientations are those given by linear orders. If $S$ is the matrix of the orientation given by $<$, then $M_{G,<}(y,-1)=yI-S$, and by \eqref{eq:det} we have $\det(yI-S)=(-1)^n\E_{G,<}(-1,y,-1)$. Apply Theorem~\ref{thm:minus} with $x_0=-1$.
\end{proof}

This is consistent with the computation of
Mira-Alban\'es~\cite{Mira}: among graphs with at most
seven vertices, exactly $46$ graphs containing an even
cycle have a matching-matrix determinant independent
of the labelling. By Corollary~\ref{cor:skew}, every
such graph must have all its blocks complete or odd cycles. When all orientations are allowed, the condition is that $G$ has no even cycles~\cite{Cavers}, or equivalently that every block is an edge, an odd cycle or a single vertex. So, passing from all orientations to the acyclic ones, we gain exactly the graphs in which some block is a complete graph on at least four vertices.

\begin{remark}
In parts (iii) and (iv) of Theorem~\ref{thm:minus} one variable has to stay free. Let $G$ be the disjoint union of a $4$-cycle and an edge. Since $\E_{K_2,<}(x,1,t)=x^2+xt$ vanishes at $(x,t)=(1,-1)$, we have $\E_{G,<}(1,1,-1)=0$ for every order, although $G$ has a block which is neither complete nor an odd cycle.
\end{remark}

\section{Averages and other values of \texorpdfstring{$t$}{t}}\label{sec:end}

If a polynomial is to be attached to $G$ without choosing an order, a natural candidate is the mean $\overline{\E}_G$ of $\E_{G,<}$ over all $n!$ orders. It is easy to describe.

\begin{proposition}
For every graph $G$,
\[
\overline{\E}_G(x,y,t)=\sum_{\sigma\in\Sy(G)}x^{\cyc(\sigma)}y^{\fix(\sigma)}\prod_{C}\frac{t\,A_{|C|-1}(t)}{(|C|-1)!},
\]
where $C$ runs over the cycles of $\sigma$ of length at least two.
\end{proposition}
\begin{proof}
In a uniformly random order of $V$, the relative orders on disjoint sets of vertices are independent. So the mean of $t^{\exc_<(\sigma)}$ is the product of the means over the cycles of $\sigma$, which are given by Lemma~\ref{lem:average}.
\end{proof}

Theorem~\ref{thm:main} covers all positive values of $t$, and Theorem~\ref{thm:minus} the value $-1$. For other negative values a single number may fail to detect the order. For example, if $G$ is $K_5$ with one edge removed, then $\E_{G,<}(1,1,-3)=-26$ for all $120$ orders, although $G$ is not a block graph. If one variable is left free, the averaging argument still works for most values of $t$.
\[
\begin{array}{c|cccc}
d&1&2&3&4\\ \hline
\text{Number of orders}&48&36&24&12\\
\E_{G,<}(1,1,-3)&-26&-26&-26&-26
\end{array}
\]
\begin{proposition}\label{prop:neg}
Let $t_0\notin\{0,1\}$ be a real number which is not a zero of any of the polynomials $A_1,A_2,A_3,\dots$. Then $\E_{G,<}(x,1,t_0)$ is order-independent if and only if every block of $G$ is complete. In particular, this holds for every rational $t_0\notin\{0,1,-1\}$.

\end{proposition}
\begin{proof}
One direction is Proposition~\ref{prop:block}. For the other, suppose that some block is not complete, take $a,b,c$ as in Lemma~\ref{lem:path}, and let $k\ge4$ be the smallest length of a cycle, even or odd, containing the path $a\,b\,c$. Average the identity of Lemma~\ref{lem:four} at $y=1$, $t=t_0$ over all orders on $(V\setminus\{a,b,c\})\cup\{z\}$, as in the proof of Theorem~\ref{thm:minus}. Again $\cyc(\sigma)\le n-k+1$ for $\sigma\in T$, with equality only if $\sigma$ consists of a cycle of length $k$ and fixed points. So the coefficient of $x^{n-k+1}$ in the average is
\[
(t_0-1)^2\,N\,\frac{t_0A_{k-3}(t_0)}{(k-3)!}\neq0,
\]
where $N>0$ is the number of directed cycles of length $k$ containing $a\to b\to c$ or $c\to b\to a$. Hence $\E_{G,<}(x,1,t_0)$ is not order-independent. Finally, $A_m$ has integer coefficients, and its leading and constant coefficients are $1$, so its only possible rational zeros are $1$ and $-1$.
\end{proof}
\begin{remark}
Combining Theorem~\ref{thm:main},
Theorem~\ref{thm:minus} and
Proposition~\ref{prop:neg}, we see that for every
rational $t_0\notin\{0,1,-1\}$, the polynomial
$\E_{G,<}(x,1,t_0)$ is order-independent if and only
if every block of $G$ is complete. At $t_0=-1$,
odd-cycle blocks are also allowed. The values
$t_0=0$ and $t_0=1$ are trivially order-independent.
\end{remark}
\begin{question}
Does the conclusion of Proposition~\ref{prop:neg}
remain valid when $t_0\ne -1$ is a real zero of an
Eulerian polynomial? For example, what happens at
$t_0=-2+\sqrt{3}$, a zero of
$A_3(t)=1+4t+t^2$?
\end{question}

The other questions concern the results of Sections~\ref{sec:variance} and~\ref{sec:rotate}.
\begin{question}
Which graphs $G$ attain the upper bound
\[
\#\{\E_{G,<}(x,y,t):<\}\le N(G)?
\]
Equivalently, for which graphs do distinct similarity
classes always give rise to distinct unweighted
polynomials?

For each $n\in\{4,5,6\}$, exhaustive computations
up to isomorphism yield exactly two $2$-connected
examples: $C_n$ and the graph obtained from $C_n$
by adding a chord whose endpoints are at distance
two along the cycle. For $n=7$, additional examples
appear.
\end{question}

\begin{question}
Fix $x_0,y_0>0$, and consider the probability
distribution on $\Sy(G)$ given by
\[
\mathbb P(\sigma)=
\frac{x_0^{\cyc(\sigma)}y_0^{\fix(\sigma)}}
{\displaystyle\sum_{\pi\in\Sy(G)}
x_0^{\cyc(\pi)}y_0^{\fix(\pi)}}.
\]
Which linear orders $<$ minimize or maximize
$\operatorname{Var}(\exc_<(\sigma))$?

Can the lower bound for the chromatic number
$\chi(G)$ in Theorem~\ref{thm:chi} be improved
in terms of the minimum variance?
\end{question}

\end{document}